%% file: p22.tex
\documentclass[11pt]{article}
\ifdefined\pdfinfoomitdate\pdfinfoomitdate=1\relax\fi
\usepackage[letterpaper,margin=1in]{geometry}
\usepackage{amsmath,amssymb,amsthm}
\usepackage{booktabs}
\usepackage{float}
\usepackage[labelfont=bf,font=small]{caption}
\usepackage{microtype}
\usepackage[hidelinks]{hyperref}
\usepackage{xcolor}
\usepackage{tikz}
\usetikzlibrary{decorations.pathreplacing}

\newenvironment{illustration}
  {\par\smallskip\noindent\begin{minipage}{\linewidth}\setlength{\intextsep}{8pt}}
  {\end{minipage}\par}
\newtheorem{proposition}{Proposition}
\newcommand{\Ptwentytwo}{71{,}555{,}924{,}581{,}522{,}336{,}649{,}448{,}907{,}874{,}459{,}537{,}213{,}444{,}374{,}743{,}303}
\newcommand{\Ttwentytwo}{74{,}185{,}407{,}413{,}107{,}857{,}526{,}886{,}872{,}764{,}874{,}547{,}923{,}913{,}665{,}447{,}071}
\newcommand{\topoffset}{2{,}629{,}482{,}831{,}585{,}520{,}877{,}437{,}964{,}890{,}415{,}010{,}710{,}469{,}290{,}703{,}768}

\title{\bf The number of labeled partial orders and topologies on 22 points}
\author{Rafael Ayala\thanks{\texttt{rayala@us.es}}\\
{\small Department of Computer Science and Artificial Intelligence, Universidad de Sevilla, Seville, Spain}}
\date{}

\begin{document}
\maketitle

\begin{abstract}
The number of labeled partial orders, or equivalently labeled $T_0$ topologies,
on a set of twenty-two points is
\[
  P(22)=\Ptwentytwo.
\]
The Stirling transform gives
\[
  T(22)=\Ttwentytwo
\]
labeled topologies in all.
We count the partially ordered sets (posets) on twenty-two points according
to their number of minimal points, those with no point strictly below them.
One or two minimal points require only $P(21)$, recently determined by
Li. Seven or more require sums over posets on at most fifteen points, known
from our computation for nineteen points. The cases of three, four, five
and six minimal points remain. They correspond to choosing a poset on
twenty-one points together with two, three, four or five of its points, no
two of which are comparable. As in Li's computation, we fix two incomparable
points and sort the other nineteen into seven classes according to how they
compare with each of the two. A table with one entry for each choice of class
sizes then gives the totals for two, three and four incomparable points. For
five points we show that the number of such sets in any poset is a sum of
terms attached to single points and to incomparable pairs. The same table
therefore also gives the case of six minimal points, which would otherwise
need a new sum over posets on sixteen points. The table has $14{,}524$
distinct entries. We computed $14{,}256$ of them directly, most of them in
more than one way. The other $268$ come from identities that express them
through smaller tables or through other entries. We
check $P(22)$ against congruences obtained from counts on fewer points and
from posets fixed by specified permutations. Evaluating three new sums over
posets on sixteen, seventeen and eighteen points with the same program, we
also recover $P(21)$ from the Ern\'e--Stege formula.
\end{abstract}

\section{Introduction}

A topology on a finite set $X$ is a family of subsets of $X$, called
\emph{open}, that contains $\varnothing$ and $X$ and contains the union and
the intersection of any two of its members. On $X=\{a,b\}$ there are four
topologies. Both singletons can be open, only $\{a\}$, only $\{b\}$, or
neither. In the first three, some open set contains one of the two points
and not the other. Such a topology is called $T_0$. In the fourth, the two
points belong to exactly the same open sets.

A $T_0$ topology on a finite set is the same thing as a partial order on its
points. Given the topology, put $x\le y$ when every open set containing $y$
also contains $x$. Given the order, the open sets are the subsets that are
\emph{downward closed}. Such a subset contains, with each of its points, every
point below it. For example, the topology
$\{\varnothing,\{a\},\{a,b\}\}$ corresponds to the order $a<b$. The subset
$\{b\}$ is not downward closed, since it omits $a$. A set with a partial
order is called a \emph{partially ordered set}, or \emph{poset}.

In a topology that is not $T_0$, the points fall into blocks of points that
no open set separates. The blocks themselves carry a $T_0$ topology, hence
a partial order. Conversely, a partition of the points into blocks and a
partial order on the blocks determine the topology. Write $P(k)$ for the number of
partial orders on $k$ labeled points and $S(n,k)$ for the number of
partitions of $n$ labeled points into $k$ nonempty blocks. The number $T(n)$
of topologies on $n$ labeled points is then
\begin{equation}\label{eq:stirling}
 T(n)=\sum_{k=0}^n S(n,k)P(k).
\end{equation}
On two points, the partition into two singletons gives the $P(2)=3$
topologies that come from partial orders, and the partition into one block
gives the fourth. The sequences $P(n)$ and $T(n)$ are \texttt{A001035} and
\texttt{A000798}, respectively~\cite{OEIS}. Since $S(n,n)=1$, the count
$P(n)$ is the only new term needed for $T(n)$ once the smaller counts are
known. Our earlier papers~\cite{Ayala19,Ayala20} develop these
correspondences in more detail.

Ern\'e and Stege~\cite{ErneStege} related the labeled counts to sums over
smaller posets. Heitzig and Reinhold~\cite{HeitzigReinhold} and Brinkmann
and McKay~\cite{BrinkmannMcKay} generated the unlabeled posets on fourteen
and on sixteen points, which gave the labeled counts through eighteen.
We obtained $P(19)$ by inserting a single point into the posets on fifteen
points~\cite{Ayala19}, and $P(20)$ by prescribing two or more minimal points
above posets on at most fifteen points~\cite{Ayala20}. Jo~\cite{Jo20} found
$P(20)$ independently by a different method. Li~\cite{Li21} then determined
$P(21)$ with a method that does not generate unlabeled posets at all. It
counts the posets on twenty points that contain a given pair of incomparable
points, separately for each way the other eighteen points can be compared
with that pair.

Here we determine $P(22)$ and $T(22)$. The computation follows the outline
of Li's. A point of a poset is \emph{minimal} if no point lies strictly
below it. We count the posets on twenty-two points separately for each
number $k$ of minimal points. For example, of the $19$ posets on three
points, nine have one minimal point, nine have two, and the single poset
with no comparisons has three. For $k=1$ and $k=2$ the count is a multiple
of $P(21)$. For $k\ge7$ it follows from the numbers of downward closed
subsets of the posets on at most fifteen points, which our nineteen-point
computation recorded~\cite{data19}. The four cases $k=3,4,5,6$ are the
work of this paper.

A correspondence used in~\cite{Li21} turns these four cases into counts on
twenty-one points. The posets on $n+1$ points with $k+1$ prescribed minimal
points, and no others, are as numerous as the posets on $n$ points in which
$k$ prescribed points are pairwise incomparable. We therefore need, over all
posets on twenty-one points, the total numbers of sets of two, three, four
and five pairwise incomparable points. Three of these totals have known
expressions in terms of a single table. Take an ordered pair $(x,y)$ of
incomparable points. Any other point lies below, above or beside $x$, and
likewise for $y$. A point cannot lie below one of them and above the other.
This leaves seven possibilities, and the other nineteen points are sorted
into seven classes accordingly. A table entry is the number of posets with
a fixed assignment of the nineteen points to classes of given sizes.
Summing the entries with suitable weights counts the incomparable pairs,
triples and quadruples~\cite{Li21}.

For twenty-one points the computation of~\cite{Li21} needed only these
three totals, because the case of six minimal points was still covered by
posets on fifteen points. At twenty-two points it is not. It would need
the sum of $d(Q)^6$ over the posets $Q$ on sixteen points, where $d(Q)$ is
the number of downward closed subsets of $Q$. We avoid this sum.
Section~\ref{sec:five} shows that the number of sets of five pairwise
incomparable points of any poset can be written as a sum of terms, each of
which depends on one point or on one incomparable pair. Only the numbers of
points below and above them enter. The table of classes contains this
information, so the same table gives the fourth total as well.

The table for nineteen points has $14{,}524$ distinct entries. Each is
evaluated by the program of~\cite{Li21}, which deletes one point at a time
and remembers the smaller problems it has already solved. Our contribution
to this part is the organization of the work. Entries are solved whole, the
entries with the same number of points beside both $x$ and $y$ are solved
together, several processes share one store of solved problems, and a
single hard entry can be divided among processes.
Section~\ref{sec:computation} describes these steps and
Section~\ref{sec:validation} the checks. Among the checks, the same program
evaluates three sums of powers of $d(Q)$ on sixteen, seventeen and eighteen
points. With them the Ern\'e--Stege formula reproduces $P(21)$ without
using any table of classes.

\section{Method}\label{sec:method}

\subsection{Counting by the number of minimal points}\label{sec:layers}

Let $L(n,k)$ be the number of posets on $n$ labeled points with exactly $k$
minimal points. Every nonempty finite poset has at least one minimal point,
so
\begin{equation}\label{eq:layers}
 P(n)=\sum_{k=1}^{n}L(n,k).
\end{equation}

\begin{illustration}
Figure~\ref{fig:layers} sorts the $19$ posets on three points in this way.

\input{figures/layers}
\end{illustration}

Two of the layers are easy. If $x$ is the only minimal point, then $x$ lies
below every other point. Indeed, descending from any point must end at a
point with nothing below it, and $x$ is the only such point. The order on the
other $n-1$ points is arbitrary, and there are $n$ choices for $x$. Hence
\begin{equation}\label{eq:one}
 L(n,1)=n\,P(n-1).
\end{equation}
On three points this gives $3\cdot P(2)=9$. The second layer has an equally
simple form,
\begin{equation}\label{eq:two}
 L(n,2)=\binom n2 P(n-1),
\end{equation}
which gives $3\cdot3=9$ on three points. It is the case $k=1$ of the
correspondence in the next subsection.

At the other end, a count from our previous paper applies. Let $d(Q)$
denote the number of downward closed subsets, or \emph{ideals}, of a poset
$Q$, and let
\begin{equation}\label{eq:moment}
 G(m,k)=\sum_{Q\text{ on }[m]}d(Q)^k .
\end{equation}
Fix $k$ of the $n$ points and require them to be minimal. Other points may
be minimal too. The order on the other $m=n-k$ points is some poset $Q$. A
prescribed point is determined by the set of points above it. If it lies below
$a$, it lies below every point above $a$, so this set is closed upwards in
$Q$. Any upward closed subset can occur, and its complement is an ideal, so
each prescribed point has $d(Q)$ choices. The $k$ choices are independent.
Thus there are $G(n-k,k)$ posets on $n$ points in which $k$ given points
are minimal~\cite{Ayala20}.

Summing over the $\binom nk$ choices of the $k$ points counts a poset with
exactly $j$ minimal points once for each $k$-element subset of its minimal
points, that is, $\binom jk$ times. Therefore
\begin{equation}\label{eq:top}
 \binom nk G(n-k,k)=\sum_{j=k}^{n}\binom jk L(n,j).
\end{equation}
Starting at $k=n$ and going down, each equation gives one new layer,
\begin{equation}\label{eq:peel}
 L(n,k)=\binom nk G(n-k,k)-\sum_{j=k+1}^{n}\binom jk L(n,j).
\end{equation}
For example, on three points $L(3,3)=G(0,3)=1$. Next, $G(1,2)=2^2=4$,
since the one-point poset has two ideals. Equation~\eqref{eq:peel} gives
$L(3,2)=3\cdot4-3\cdot1=9$.

For $m\le15$ the histograms from our nineteen-point
computation~\cite{data19} list the number of labeled $m$-point posets with
each value of $d$, so every $G(m,k)$ with $m\le15$ is available. On
twenty-two points this covers the layers with $n-k\le15$, that is,
$k\ge7$. The layers $k=3,4,5,6$ would require $G(19,3)$, $G(18,4)$,
$G(17,5)$ and $G(16,6)$.

\begin{illustration}
Figure~\ref{fig:sources} shows where each of the twenty-two layers comes
from.

\input{figures/sources}
\end{illustration}

\subsection{Minimal points and incomparable points}\label{sec:bijection}

Two points of a poset are \emph{incomparable} if neither lies below the
other. An \emph{antichain} is a set of pairwise incomparable points. Let
$A_k(n)$ be the number of ways to choose a poset on $n$ labeled points and
an antichain of $k$ of its points. For example, $A_0(n)=P(n)$ and
$A_1(n)=nP(n)$, since the empty set and every single point are antichains.
On two points, only the poset without comparisons has an antichain of size
two, so $A_2(2)=1$.

\begin{proposition}[\cite{Li21}]\label{prop:bijection}
For $n\ge0$ and $0\le k\le n$,
\begin{equation}\label{eq:bijection}
 (k+1)\,L(n+1,k+1)=(n+1)\,A_k(n).
\end{equation}
\end{proposition}

With $k=0$ this is~\eqref{eq:one}, and with $k=1$ it is~\eqref{eq:two}.
With $n=2$ and $k=2$ it reads $3L(3,3)=3A_2(2)$, and both sides equal $3$.
We include a short proof, because the construction is also the simplest
instance of a step used later for the table.

\begin{proof}
Fix a set $X$ of $n+1$ points, a point $x\in X$ and a set $S$ of $k$ other
points. We show that the posets on $X$ whose minimal points are exactly the
points of $S\cup\{x\}$ are as numerous as the posets on $X\setminus\{x\}$
in which $S$ is an antichain.

Let $R$ be a poset on $X$ whose set of minimal points is $S\cup\{x\}$.
Delete $x$, and let $U$ be the set of points that were above $x$. The
remaining poset $Q$ and the set $U$ determine $R$. The set $U$ is closed
upwards in $Q$. Its complement $I$ is an ideal of $Q$. A point of $I$ is not
above $x$, so it is above or equal to some other minimal point of $R$, that
is, some point of $S$. The points of $S$ themselves are in $I$ and are
minimal there. Thus $I$ is an ideal of $Q$ whose minimal points are exactly
the points of $S$. Conversely, given a poset $Q$ on $X\setminus\{x\}$ and such
an ideal $I$, placing $x$ below the points outside $I$ gives a poset whose
minimal points are $S\cup\{x\}$.

The comparisons of $Q$ are of three kinds. Some are between two points of
$I$, some between two points of $U$, and the others go from a point of $I$
up to a point of $U$. None goes from $U$ up to $I$, because $I$ is an
ideal. We now change only the third kind. Define $Q^*$ on the same points
by keeping the comparisons inside $I$ and inside $U$, and putting
\begin{equation}\label{eq:reverse}
 u<i \ \text{ in } Q^* \quad\Longleftrightarrow\quad
 i\not<u \ \text{ in } Q \qquad (i\in I,\ u\in U).
\end{equation}
In words, the comparisons across the cut are reversed, and present and
absent are exchanged.

We check that $Q^*$ is a partial order. Since all comparisons across the
cut now go from $U$ up to $I$, no cycle can arise, and transitivity has to
be checked only for chains that cross the cut once. Suppose $u<i$ in $Q^*$
and $i<i'$ inside $I$. If $u<i'$ failed in $Q^*$, then $i'<u$ in $Q$,
and with $i<i'$ this would give $i<u$ in $Q$, contrary to $u<i$ in $Q^*$.
Suppose instead $u'<u$ inside $U$ and $u<i$ in $Q^*$. If $u'<i$ failed
in $Q^*$, then $i<u'$ in $Q$, hence $i<u$ in $Q$, again a contradiction.

In $Q^*$ the set $S$ is an antichain, because the comparisons inside $I$
are unchanged and the points of $S$ are the minimal points of $I$. The points
above or equal to a point of $S$ in $Q^*$ are exactly the points of $I$.
No point of $U$ is among them, since nothing goes from $I$ up to $U$ any more.

Conversely, let $Q^*$ be any poset on $X\setminus\{x\}$ in which $S$ is an
antichain. Let $I$ consist of the points above or equal to some point of
$S$, and let $U$ be the rest. Comparisons across the cut can only go from $U$
up to $I$. Applying~\eqref{eq:reverse} once more, with the roles exchanged,
gives a poset $Q$ in which $I$ is an ideal with minimal points $S$. The two
constructions undo each other. This proves the claim.

There are $\binom{n+1}{k+1}$ choices for the set of minimal points and
$\binom nk$ choices for $S$ inside $X\setminus\{x\}$. Both counts are the same
for every choice. Hence
$L(n+1,k+1)/\binom{n+1}{k+1}=A_k(n)/\binom nk$, which
is~\eqref{eq:bijection}.
\end{proof}

\begin{illustration}
Figure~\ref{fig:bijection} carries out the construction on a poset with
five points.

\input{figures/bijection}
\end{illustration}

For twenty-two points we take $n=21$. By~\eqref{eq:bijection},
\begin{equation}\label{eq:four}
 L(22,3)=\tfrac{22}{3}A_2(21),\quad
 L(22,4)=\tfrac{22}{4}A_3(21),\quad
 L(22,5)=\tfrac{22}{5}A_4(21),\quad
 L(22,6)=\tfrac{22}{6}A_5(21).
\end{equation}
For example, on four points the posets with three minimal points number
$L(4,3)=\tfrac43A_2(3)$. The $19$ posets on three points contain $21$
incomparable pairs in all, so $L(4,3)=28$. Together with
$L(4,1)=4\cdot19$, $L(4,2)=6\cdot19$ and $L(4,4)=1$ this gives
$76+114+28+1=219=P(4)$.

\subsection{An incomparable pair and its seven classes}\label{sec:classes}

To count incomparable pairs over all posets on $n$ points, fix two points
$x$ and $y$ and require them to be incomparable. Let $v$ be any other
point. It lies below $x$, above $x$, or is incomparable with $x$, and the
same three possibilities exist for $y$. Two of the nine combinations cannot
occur. If $v$ were below $x$ and above $y$, then $y<v<x$ would make $x$
and $y$ comparable. The same holds with $x$ and $y$ exchanged. Seven
combinations remain. We call them the \emph{classes} of $v$ with respect to
$(x,y)$. The \emph{center} holds the points incomparable with both $x$ and
$y$. The other six classes are arranged in a cycle, the \emph{rim}, in the
order
\begin{equation}\label{eq:rim}
\begin{array}{lll}
 z_0\colon\ \text{below both},& z_1\colon\ \text{below $x$ only},&
 z_2\colon\ \text{above $y$ only},\\
 z_3\colon\ \text{above both},& z_4\colon\ \text{above $x$ only},&
 z_5\colon\ \text{below $y$ only}.
\end{array}
\end{equation}
We also write $c$ and $z_0,\ldots,z_5$ for the numbers of points in the
center and in the six rim classes. They add up to $n-2$.

The classes of two points $v$ and $w$ restrict how $v$ and $w$ can be
compared with each other. If $v$ is below $x$ and $w$ is above $x$, then
$v<w$ is forced. If $v$ is below $x$ only and $w$ is below $y$ only, then
neither $v<w$ nor $w<v$ is possible. The first would put $v$ below $y$,
the second would put $w$ below $x$. In the remaining cases a comparison is
possible in one direction only, unless $v$ and $w$ are in the same class,
where both directions are possible. Going through the pairs of classes
gives the following rules.
\begin{itemize}
\item Inside a class any partial order is allowed.
\item Between classes that are neighbors on the rim, and between the center
and any rim class, a comparison is optional and can go in one direction
only.
\item Between rim classes that are not neighbors, the comparison is either
forced or impossible.
\end{itemize}

\begin{illustration}
Figure~\ref{fig:wheel} shows the seven classes and the directions of the
optional comparisons.

\input{figures/wheel}
\end{illustration}

Fix the points $x,y$ and an assignment of the other $n-2$ points to classes
of sizes $(c;z_0,\ldots,z_5)$. Let $W(c;z_0,\ldots,z_5)$ be the number of
posets on the $n$ points in which $x$ and $y$ are incomparable and every
other point lies in its assigned class. The comparisons with $x$ and $y$ are
then prescribed, so $W$ counts the admissible orders on the other $n-2$
points. It depends only on the seven sizes. We call the list of these
numbers the \emph{table} for $n-2$ free points, and each number a
\emph{row}.

For example, with two free points there are six kinds of row. If both
points are in the same class, any of the $P(2)=3$ orders on them is allowed.
If they are in neighboring rim classes, or one is in the center and the other on
the rim, there are two possibilities, the optional comparison or none. In
all other cases there is one.

The value of a row does not change when the six rim sizes are rotated or
reflected~\cite{Li21}. Two of these symmetries are visible directly.
Exchanging the names of $x$ and $y$ exchanges $z_1$ with $z_5$ and $z_2$
with $z_4$. Reversing the whole order exchanges below and above, which moves
each rim class to the opposite one. A rotation by one step is less obvious.
It comes from the reversal~\eqref{eq:reverse} applied to the cut that
separates one class from all the others, and we refer to~\cite{Li21} for
the argument. As a result, one row has to be computed for each family of
at most twelve rotations and reflections.

The number of ways to choose the ordered pair $(x,y)$ and to distribute
the other labels over the classes is
\begin{equation}\label{eq:mult}
 \mu(c;z)=\frac{n!}{c!\,z_0!\,z_1!\cdots z_5!}.
\end{equation}
Every poset with an ordered incomparable pair is counted in exactly one
row. An unordered pair gives two ordered pairs, so
\begin{equation}\label{eq:a2}
 2A_2(n)=\sum_{(c;z)}\mu(c;z)\,W(c;z),
\end{equation}
where the sum runs over all lists of seven nonnegative sizes adding up to
$n-2$. A third point extends the pair $\{x,y\}$ to an antichain exactly
when it lies in the center. Each antichain of three points arises from six
ordered pairs, each time with one choice of the third point. Therefore
\begin{equation}\label{eq:a3}
 6A_3(n)=\sum_{(c;z)}\mu(c;z)\,W(c;z)\,c .
\end{equation}

\begin{illustration}
Figure~\ref{fig:table4} evaluates both sums on four points.

\input{figures/table4}
\end{illustration}

For four points the center alone is not enough. Two points of the center
are incomparable with $x$ and $y$ but may be comparable with each other.
Li~\cite{Li21} found a weight that corrects for this using only the class
sizes. With $a=z_0$ points below both and $g=z_3$ above both,
\begin{equation}\label{eq:a4}
 12A_4(n)=\sum_{(c;z)}\mu(c;z)\,W(c;z)
   \left[2\binom a2-ac-2ag+\binom c2\right].
\end{equation}
The individual terms of this sum do not count antichains of a single
poset. The identity holds after summing over all posets. Its proof
in~\cite{Li21} adds one auxiliary label and uses bijections of the set of
all posets under which any chosen point becomes incomparable with all the
others. The three sums~\eqref{eq:a2}--\eqref{eq:a4} with $n=21$ give the layers with
three, four and five minimal points. We use them unchanged.

\subsection{Five incomparable points}\label{sec:five}

The layer with six minimal points needs $A_5(21)$. A weight in the style
of~\eqref{eq:a4} would have to account for three further points. We proceed
differently, and count the antichains of five points in one poset at a
time.

Let $P$ be a poset on $n$ points. Call a pair of points of $P$
\emph{bad} if the two points are comparable. A set $T$ of five points is an
antichain exactly when it contains no bad pair. To detect this, add a term
for each set $E$ of bad pairs contained in $T$, with sign $+1$ when
$E$ has an even number of pairs and $-1$ when it has an odd number. If $T$
contains $t$ bad pairs, the result is
\begin{equation}\label{eq:sieve}
 \sum_{E}(-1)^{|E|}=\sum_{j=0}^{t}(-1)^j\binom tj=(1-1)^t ,
\end{equation}
which is $1$ when $t=0$ and $0$ otherwise. Summing over all $T$ counts the
antichains.

Take the poset on seven points with a single comparison $a<b$. There are
$\binom75=21$ sets of five points. With $E=\varnothing$ each contributes
$+1$. The only other choice is $E=\{ab\}$, which requires $a,b\in T$. The
other three points of $T$ are then chosen among five, in $\binom53=10$ ways,
each with sign $-1$. The result is $21-10=11$. Indeed, an antichain of five
points consists of the five isolated points, or of four of them and one of
$a,b$, and $1+2\cdot5=11$.

When comparisons share points, most sets $E$ cancel. Take a chain
$a<b<c$ and four isolated points, again seven points in all. There are
three bad pairs, $ab$, $bc$ and $ac$. The sets $E=\{ab,bc\}$ and
$E=\{ab,bc,ac\}$ involve the same three points and have opposite signs, so
together they contribute nothing. What remains is $E=\varnothing$, the
three single pairs, and the two sets $\{ab,ac\}$ and $\{ac,bc\}$. In
$\{ab,ac\}$ one point lies below two others. In $\{ac,bc\}$ one point lies
above two others. A single pair leaves three points of $T$ to choose among
five. A set $E$ on three points leaves two points to choose among four.
The count is
\[
 \binom75-3\binom53+2\binom42=21-30+12=3 ,
\]
which is correct. The antichains of five points are the four isolated
points together with one of $a,b,c$.

The cancellation is general. Regard a set $E$ of bad pairs as a set of
comparisons $u<v$ of $P$. Suppose $E$ contains two comparisons that follow
each other, $u<v$ and $v<w$. Then $uw$ is also a bad pair of $T$. Collect
all sets $E$ that generate the same comparisons by transitivity. They share
the comparisons that cannot be obtained from the others, and they differ
in the comparisons that can, each of which may be present or absent. If
there is at least one comparison of the second kind, the signs cancel
as in~\eqref{eq:sieve}. Hence only the sets $E$ without two consecutive
comparisons survive, each with the sign $(-1)^{|E|}$. In such a set every
point that occurs is either the lower point of all its pairs or the upper
point of all its pairs. We call $E$ a \emph{two-level pattern}, with its
\emph{lower points} and its \emph{upper points}.

\begin{illustration}
Figure~\ref{fig:patterns} lists the shapes of two-level patterns on at most
five points.

\input{figures/patterns}
\end{illustration}

A two-level pattern inside a set of five points has at most five points
that occur. Its smaller side therefore has one or two points. This is the
reason why single points and pairs suffice. We organize the sum by the
smaller side. When both sides have the same size, we take the lower side.

Fix a set $R$ of $r$ points to be the lower points, and let the pattern
have $b$ upper points. Every upper point must be above at least one point
of $R$, and every point of $R$ must be used. Suppose first that we drop the
second requirement and allow only the lower points in some subset
$R'\subseteq R$. An upper point $w$ that is above $j\ge1$ points of $R'$
can be joined to any nonempty set of them. The signed number of ways is
$\sum_{i\ge1}(-1)^i\binom ji=-1$. A point above no point of $R'$ cannot be
an upper point. Let $u(R')$ be the number of points outside $R$ that are above
at least one point of $R'$. Choosing the $b$ upper points among them
contributes $(-1)^b\binom{u(R')}{b}$. The remaining $5-r-b$ points of $T$
are arbitrary points outside the pattern, and there are $\binom{n-r-b}{5-r-b}$
ways to choose them. To require that every point of $R$ is used, we apply
inclusion--exclusion over the subsets $R'$. The patterns with lower
points $R$ and $b$ upper points thus contribute
\begin{equation}\label{eq:shore}
 \sum_{R'\subseteq R}(-1)^{r-|R'|}\,(-1)^b\binom{u(R')}{b}\binom{n-r-b}{5-r-b}.
\end{equation}

For $r=1$ and $r=2$ the dependence on $b$ can be collected into four
functions of one variable,
\begin{align}
 F_1(u)&=\sum_{b=1}^{4}(-1)^b\binom{n-1-b}{4-b}\binom ub, &
 G_1(u)&=\sum_{b=2}^{4}(-1)^b\binom{n-1-b}{4-b}\binom ub,\label{eq:f1}\\
 F_2(u)&=(n-4)\binom u2-\binom u3, &
 G_2(u)&=-\binom u3.\label{eq:f2}
\end{align}
The functions $F_r$ are used when the $r$ points are the lower side, so that
$b\ge r$. The functions $G_r$ are used when the $r$ points are the upper side
and the lower side is strictly larger, so that $b\ge r+1$. In the second
case ``above'' and ``below'' are exchanged throughout.

For a point $x$ write $p_x$ and $q_x$ for the numbers of points strictly
below and strictly above $x$. For two points $x,y$ write $p_{xy}$ for the
number of points below at least one of them and $q_{xy}$ for the number
above at least one of them.

\begin{proposition}\label{prop:five}
Let $P$ be a poset on $n$ points. The number of antichains of five points
of $P$ is
\begin{equation}\label{eq:five}
 \binom n5+\sum_{x}H(p_x,q_x)+\sum_{\{x,y\}\text{ incomparable}}J(x,y),
\end{equation}
where the first sum runs over the points of $P$, the second over its
unordered incomparable pairs, and
\begin{align}
 H(p,q)&=F_1(q)+G_1(p)-p\,F_2(q)-q\,G_2(p),\label{eq:h}\\
 J(x,y)&=F_2(q_{xy})-F_2(q_x)-F_2(q_y)+G_2(p_{xy})-G_2(p_x)-G_2(p_y).\label{eq:j}
\end{align}
\end{proposition}
\begin{proof}
The empty pattern contributes $\binom n5$. Consider the patterns whose
smaller side is a single point $x$. If $x$ is the lower point,
\eqref{eq:shore} has two terms. The term $R'=\varnothing$ vanishes, since
no point can be an upper point. The term $R'=\{x\}$ has $u=q_x$. Summing
over $b=1,\ldots,4$ gives $F_1(q_x)$. If $x$ is the upper point and there
are at least two lower points, the same computation with the order
reversed gives $G_1(p_x)$.

Now let the smaller side be a pair $\{x,y\}$, first as lower points.
In~\eqref{eq:shore} the subsets $R'=\{x,y\}$, $\{x\}$ and $\{y\}$ have signs
$+,-,-$. If $x$ and $y$ are incomparable, the corresponding values of $u$
are $q_{xy}$, $q_x$ and $q_y$. Summing over $b=2,3$ gives the first three
terms of~\eqref{eq:j}. The last three terms arise in the same way when
$\{x,y\}$ is the upper side and $b=3$.

A pair of comparable points can also form one side of a pattern. The
comparison between them is then simply not part of the pattern. Let $x<y$ be
the lower points. The points outside the pair that are above $x$ or $y$ are
the $q_x-1$ points above $x$ other than $y$. The same $q_x-1$ points are
above $x$ alone, and $q_y$ points are above $y$. The three terms
of~\eqref{eq:shore} give
$F_2(q_x-1)-F_2(q_x-1)-F_2(q_y)=-F_2(q_y)$. Each point $y$ occurs here once
for every point below it, which gives the term $-p_yF_2(q_y)$. When $x<y$
are the upper points, the same argument gives $-G_2(p_x)$, once for each of
the $q_x$ points above $x$. Adding the four contributions that depend on a
single point gives~\eqref{eq:h}.
\end{proof}

For the poset with the single comparison $a<b$ on seven points, the only
nonzero term besides $\binom75$ is $H(0,1)=F_1(1)=-\binom53=-10$ for the
point $a$. For the chain $a<b<c$ with four isolated points,
$H(0,2)=-14$ for $a$, $H(1,1)=-10$ for $b$ and $H(2,0)=6$ for $c$. All
terms $J$ vanish, and $21-14-10+6=3$. We compared~\eqref{eq:five} with a
direct count on every poset with at most six points and on $1{,}800$ random
posets with seven to twelve points.

The same argument works for antichains of two, three and four points,
with $5$ replaced by the size of the antichain in~\eqref{eq:shore}. This
gives a second way to compute $A_2$, $A_3$ and $A_4$, which we use as a
check on~\eqref{eq:a2}--\eqref{eq:a4}. For six points the smaller side of a
pattern can have three points, and terms attached to triples of points
appear.

It remains to add~\eqref{eq:five} over all posets on $n$ labeled points.
The first term gives $\binom n5P(n)$. For the last term, each unordered
incomparable pair corresponds to two ordered pairs $(x,y)$, and the
quantities in~\eqref{eq:j} can be read from the classes
of~\eqref{eq:rim},
\begin{equation}\label{eq:read}
\begin{aligned}
 p_x&=z_0+z_1, & q_x&=z_3+z_4, & p_{xy}&=z_0+z_1+z_5,\\
 p_y&=z_0+z_5, & q_y&=z_2+z_3, & q_{xy}&=z_2+z_3+z_4 .
\end{aligned}
\end{equation}

The middle term of~\eqref{eq:five} is a sum over single points, and the
table is indexed by pairs. Let $h_x=n-1-p_x-q_x$ be the number of points
incomparable with $x$. If $h_x\ge1$, the point $x$ is the first member of
exactly $h_x$ ordered incomparable pairs. We give each of them the share
$H(p_x,q_x)/h_x$. In terms of the classes, $h_x=c+z_2+z_5+1$, where the
last unit is $y$ itself. If $h_x=0$, the point $x$ is comparable with every
other point. The poset then consists of an arbitrary poset on the $p$
points below $x$, the point $x$, and an arbitrary poset on the $n-1-p$
points above $x$, with everything in the first part below everything in the
second. There are $n\binom{n-1}{p}P(p)P(n-1-p)$ such posets with a chosen
point $x$. Altogether
\begin{equation}\label{eq:a5}
\begin{aligned}
 A_5(n)={}&\binom n5P(n)
   +\sum_{p=0}^{n-1}n\binom{n-1}{p}P(p)\,P(n-1-p)\,H(p,n-1-p)\\
 &+\sum_{(c;z)}\mu(c;z)\,W(c;z)
   \left[\frac{H(p_x,q_x)}{h_x}+\frac{J(x,y)}{2}\right],
\end{aligned}
\end{equation}
with $p_x,q_x,h_x$ and $J(x,y)$ expressed through the class sizes as
above. The individual terms are rational numbers, and the total is an
integer.

On six points, \eqref{eq:a5} gives $A_5(6)=378$ from the table for four free
points, in agreement with a direct count over the $130{,}023$ posets. By
\eqref{eq:bijection}, the posets on seven points with six minimal points
number $\tfrac76\cdot378=441$. This is also the value of~\eqref{eq:peel}
for $n=7$ and $k=6$, namely $7\cdot G(1,6)-7=7\cdot64-7$.

\subsection{Evaluating one row}\label{sec:row}

A row $W(c;z)$ counts the partial orders on $n-2$ points in which certain
comparisons are forced, certain others are impossible, and the rest are
optional in one or both directions, as described in
Section~\ref{sec:classes}. The forced and impossible comparisons can be set
aside. What has to be counted are the sets of optional comparisons that
do not select both directions of a pair and are closed under
transitivity. If $u<v$ and $v<w$ are selected and $u<w$ is
optional, then $u<w$ must be selected as well.

The program of~\cite{Li21} counts these sets by deleting one point at a
time. Choose a point $v$. Decide which of its optional comparisons are
selected, that is, which points lie below $v$ and which lie above it.
For each decision, delete $v$. Among the other points some optional
comparisons have now become forced, namely those from a point chosen below
$v$ to a point chosen above $v$. Others have become impossible. The
remaining optional comparisons form a smaller problem of the same kind.
The count is the sum over all decisions at $v$ of the counts of the smaller
problems. Many decisions lead to the same smaller problem, and the same
smaller problems occur in different rows. The program stores every
problem it has solved, in a form that does not depend on the names of the
points, and looks each new problem up before solving it. A pair of points
that takes part in no transitivity condition contributes a factor $2$ or
$3$ and is removed first. When all optional comparisons lie inside a
single class with no further conditions, the answer is a known $P(k)$.

For example, take the row with one point $v$ in the center and one point
$w$ in each of two neighboring rim classes $z_2$ and $z_3$. The
optional comparisons are $v<w_2$, $v<w_3$ and $w_2<w_3$. Delete $v$. If
$v$ is below neither point, or below $w_3$ only, or below both, the
comparison $w_2<w_3$ stays optional and contributes two possibilities. If
$v$ is below $w_2$ only, then $w_2<w_3$ would force $v<w_3$, so it has
become impossible. The row equals $2+2+2+1=7$.

\section{Computation}\label{sec:computation}

\subsection{The table for nineteen points}\label{sec:table}

With $n=21$ there are nineteen free points. They can be distributed over
the seven classes in $\binom{25}{6}=177{,}100$ ways when only the sizes
matter. Rotations and reflections of the rim reduce these to $15{,}497$
rows. Further rows have equal values because their optional comparisons
differ only by reversals of the kind~\eqref{eq:reverse} or by a reversal of
the whole order~\cite{Li21}. This leaves $14{,}524$ distinct values.
Table~\ref{tab:center} lists the rows by the size of the center.

\begin{table}[!htbp]
\centering
\small
\begin{tabular}{@{}rrr@{\qquad\qquad}rrr@{}}
\toprule
Center $c$ & Rows & Solved here & Center $c$ & Rows & Solved here\\
\midrule
$0$ & $3{,}652$ & $55$ & $8$ & $392$ & $330$\\
$1$ & $2{,}920$ & $249$ & $9$ & $280$ & $239$\\
$2$ & $2{,}277$ & $499$ & $10$ & $185$ & $153$\\
$3$ & $1{,}782$ & $639$ & $11$ & $126$ & $96$\\
$4$ & $1{,}353$ & $667$ & $12$ & $76$ & $51$\\
$5$ & $1{,}032$ & $625$ & $13$ & $50$ & $29$\\
$6$ & $756$ & $524$ & $14$ & $26$ & $8$\\
$7$ & $561$ & $435$ & $15$--$19$ & $29$ & $3$\\
\bottomrule
\end{tabular}
\caption{The $15{,}497$ rows of the table for nineteen free points, up to
rotation and reflection of the rim, by the number of points in the center.
The third column counts the rows whose value was not available from smaller
tables and was computed in the main run. They represent $4{,}362$ distinct
values.}
\label{tab:center}
\end{table}

Many rows need no new computation. If the center is empty and the occupied
rim classes are separated by empty ones, no optional comparison joins
different classes, and the row is a product of poset counts. For example,
three classes of six, six and seven points with empty classes between them
give $P(6)^2P(7)$. Many other rows can be expressed through the tables for
seventeen and eighteen free points, which are published with~\cite{Li21},
by identities of the kind used there. In a preliminary phase we obtained
$10{,}122$ values in this way. A further $40$ values were expressed through other rows by linear
relations, described in Section~\ref{sec:relations}. This left $4{,}362$
values to be computed.

We did not want the result to rest on the preliminary phase. After the
main run we therefore evaluated the rows of that phase directly as well.
Of its $10{,}162$ values, $9{,}894$ were recomputed and all agree. The other
$268$ were not recomputed. In total $14{,}256$ of the $14{,}524$ values have
at least one direct evaluation.

\subsection{Organizing the evaluation}\label{sec:organization}

The rows differ greatly in difficulty. Most are solved at once from
problems already stored. A few need a very large number of new problems.
The time needed for a row cannot be predicted well from its class sizes.
We organized the run as follows.

\paragraph{Whole rows.}
Almost all the work for a hard row goes into solving and storing its smaller
problems, and these are shared by all the decisions at the first deleted
point. Dividing a row into independent parts, one for each range of first
decisions, makes every part solve most of the same problems again. We
therefore treated a row as one unit of work. A row was repeated from the
beginning if its evaluation was interrupted.

\paragraph{Rows with the same center.}
Two rows with the same number of points in the center and similar rim sizes
lead to many identical smaller problems once a few rim points have been
deleted. We evaluated all rows of one center size in a single run of the
program, in a fixed order, keeping the store of solved problems from one
row to the next.

\paragraph{One store for several processes.}
In the original program each process has its own store. We changed the
program so that the store can lie in memory shared by all processes
working at the same time. An entry of the store consists of a key that
identifies the problem and the value of its count. Two processes may write
to the same place at the same moment, and a reader could then see a key
from one problem with a value from another. To exclude this, each key is
stored combined with a hash of its value. A reader recomputes the hash from
the value it finds. If the entry is not consistent, it is ignored and the
problem is solved again. The recurrence and the counting arithmetic of the
program are untouched. The modified program is derived from the original
source by a script with fourteen replacements, so the difference can be
inspected.

\paragraph{Dividing a hard row.}
Several processes that start the same row do the same work in the same
order and gain nothing from each other. For the hardest rows we let each
process take different decisions at the first deleted point, while all of
them share one store. Each process then benefits from the smaller problems
that the others have already solved.

\subsection{Linear relations among the rows}\label{sec:relations}

Choose a point $x$ in a poset on $n$ points and record the numbers $p$,
$q$ and $h$ of points below it, above it and incomparable with it.
For $h\ge1$, the number of posets with a chosen point of a given type
$(p,q,h)$ is, up to the factor $h$, a sum of rows with $z_0+z_1=p$ and
$z_3+z_4=q$, weighted by~\eqref{eq:mult}. The same number can be
obtained without the table. Deleting $x$ leaves three groups of points with
optional comparisons between them, a problem of the kind in
Section~\ref{sec:row} with only three classes. The values of these
single-point counts for twenty-one points are part of the material
published with~\cite{Li21}. Each known value gives one linear relation
among the rows.

The preliminary phase used relations of this kind to express $40$ rows
through the others. Which rows to eliminate had been
decided from a rough estimate of their difficulty. In the main run four rows
turned out to be much harder than all others. They have six points in the
center and rim sizes $(0,0,0,1,8,4)$, $(0,0,0,1,9,3)$, $(0,0,0,2,8,3)$ and
$(0,0,1,0,3,9)$. Five of the $40$ eliminated rows, on the other hand, were
easy. We computed those five directly and solved the relations for the four
hard rows instead. The exchange is exact, since the relations are linear
with integer coefficients. Later the four hard rows were also evaluated
directly, by dividing them as described above, and the two sets of values
agree.

\subsection{Sums of powers of the ideal count}\label{sec:moments}

The program that evaluates rows can count any family of posets described
by forced, impossible and optional comparisons. In particular it can
evaluate the sums~\eqref{eq:moment}. As explained in
Section~\ref{sec:layers}, $G(m,k)$ is the number of posets on $m+k$ points
in which $k$ given points are minimal. This is one problem with a class of
$m$ points carrying an arbitrary order and $k$ further points, each of
which may lie below any points of the class and is comparable with
nothing else. To divide the work, we first decide which of two or three
of the $k$ points lie below each point of the class. This splits the class
into four or eight parts of prescribed sizes, and each choice of sizes is
evaluated separately.

In this way we computed three sums that were not known before,
\begin{equation}\label{eq:newmoments}
\begin{aligned}
 G(16,5)&=1955063573960991602774711339914357325810518,\\
 G(17,4)&=13869711205624124402259626238283707467345806,\\
 G(18,3)&=86758348640320059303808756290767274534174358 .
\end{aligned}
\end{equation}
They are the three inputs named at the end of~\cite{Ayala20} as missing for
$P(21)$ in the Ern\'e--Stege formula. Their use as a check is described in
Section~\ref{sec:validation}.

\section{Validation}\label{sec:validation}

\paragraph{Small cases.}
For $n\le6$ all posets can be listed. From the list we formed the tables for
up to four free points by sorting every poset and every ordered
incomparable pair into its row. The rows are invariant under rotation and
reflection of the rim. The sums \eqref{eq:a2}--\eqref{eq:a4}
and~\eqref{eq:a5} reproduce the directly counted $A_2,\ldots,A_5$ for every
$n\le6$. The construction in the proof of
Proposition~\ref{prop:bijection} was run on all $46{,}922$ posets on six
points with a chosen minimal point, and its image is the set of all posets on
five points with a chosen antichain. Finally, the complete procedure of this
paper with $n=6$ in place of $21$ gives the seven layers
$910161$, $2730483$, $2011065$, $448665$, $29043$, $441$, $1$ of the posets
on seven points. Their sum is $P(7)=6{,}129{,}859$.

\paragraph{Repeated evaluation of rows.}
The main run recorded $399{,}550$ evaluations of rows, since processes that
share a store often meet the same row. No two evaluations of the same row
differ. Of the $4{,}362$
values computed in the main run, $3{,}279$ were obtained in at least two of
the four ways described in Section~\ref{sec:organization}: one row in a
fresh process with its own store, a run over all rows of one center size,
processes sharing a store, and a divided row. The $9{,}894$ recomputed
values of the preliminary phase agree with the values that phase had
derived from smaller tables. To test the shared store itself, $150$ rows
were evaluated by six processes sharing one small store and taking the rows
in different orders. All $900$ results equal those of the original program.

\paragraph{Relations.}
With the four hard rows left out, the relations of
Section~\ref{sec:relations} determine eleven rows that were also evaluated
directly, the four hard ones and seven of the others that had been
eliminated. All eleven predictions are exact. An error in any of the five
rows used in the exchange would have changed these predictions. The $23$
relations that involve only rows of the preliminary phase hold as well.

\paragraph{Known sums and the Ern\'e--Stege formula.}
Evaluated as in Section~\ref{sec:moments}, the program reproduces the
published values of $G(15,3)$, $G(15,4)$, $G(16,3)$, $G(16,4)$ and
$G(17,3)$~\cite{Ayala19,Ayala20}. By~\eqref{eq:one}, \eqref{eq:two}
and~\eqref{eq:peel}, the count $P(n)$ follows from $P(n-1)$ and the sums
$G(n-k,k)$ for $3\le k\le n$. For $n\le18$ the histograms suffice. With
$G(16,3)$ the formula gives $P(19)$, and with $G(16,4)$ and $G(17,3)$ it
gives $P(20)$. With the three new sums~\eqref{eq:newmoments} it gives
\[
 P(21)=11143399635303347169354066896516456893675924711 ,
\]
the value found by Li~\cite{Li21}. This evaluation uses no table of
classes and none of the weights of Section~\ref{sec:classes}. $G(18,3)$ was
computed twice, with the class divided into four parts and into eight, with
the same result.

\paragraph{Two sets of weights.}
The totals $A_2(21)$, $A_3(21)$ and $A_4(21)$ were computed from the table
with the weights~\eqref{eq:a2}--\eqref{eq:a4} and again with the expansion
over two-level patterns of Section~\ref{sec:five}. The two computations
agree. They use the rows with different coefficients, so an error in a
single row would in general affect them differently.

\paragraph{Congruences.}
A permutation of the labels acts on the set of labeled posets. If the
permutation has prime order $p$, the number of posets is congruent modulo
$p$ to the number of posets it fixes. With several disjoint $p$-cycles the
same argument gives congruences modulo powers of $p$, and the fixed posets
can be counted from posets on fewer points~\cite{Ayala20}.
Table~\ref{tab:congruences} lists the predictions for $P(22)$ obtained in
this way. The first line is the congruence of Tuffal~\cite{Tuffal}, which
uses only $P(0),\ldots,P(21)$. For the last line, the bijection behind
\eqref{eq:a4} lets the permutations of $n+1$ labels act on the posets on
$n$ points~\cite{Li21}. A cycle of length $23$ then acts on the posets on
twenty-two points. We find that it fixes $1+22\,\sigma$ posets, where
$\sigma=36$ is the number of sets $A\subseteq\{1,\ldots,22\}$ that contain
exactly one of $i$ and $23-i$ for every $i$ and contain $i+j$ whenever they
contain $i$ and $j$ with $i+j<23$. Hence $P(22)\equiv1-36\equiv11\pmod{23}$.
The same rule gives the correct residues of $P(p-1)$ modulo $p$ for all
primes $p\le19$. The value of $P(22)$ satisfies every line of the table. The
moduli combine to $1{,}246{,}721{,}486{,}250{,}240{,}000$, about $1.2\times10^{18}$.

\begin{table}[!htbp]
\centering
\small
\begin{tabular}{@{}lrr@{}}
\toprule
Source & Modulus & Residue of $P(22)$\\
\midrule
Signed Stirling transform~\cite{Tuffal} & $22!/11!=28{,}158{,}588{,}057{,}600$ & $6{,}657{,}949{,}296{,}903$\\
Four disjoint $5$-cycles & $5^4=625$ & $178$\\
Three disjoint $7$-cycles & $7^3=343$ & $212$\\
Two disjoint $11$-cycles & $11^2=121$ & $47$\\
One $23$-cycle on $22+1$ labels & $23$ & $11$\\
\bottomrule
\end{tabular}
\caption{Residues of $P(22)$ predicted from counts on fewer points. None
of them uses the table of classes.}
\label{tab:congruences}
\end{table}

\paragraph{Magnitude.}
Two inequalities bound $P(n)$ by the two preceding terms. For the lower
bound, take a poset $R$ on $n-2$ points and two ways of adding one further
point to it, the first for the point $n-1$ and the second for the point $n$.
The comparisons of both, closed under transitivity, form a poset on $n$
points from which $R$ and the two extensions can be recovered. If $R$ has
$e(R)$ extensions by one point, this gives $P(n)\ge\sum_Re(R)^2$. The
numbers $e(R)$ add up to $P(n-1)$ over the $P(n-2)$ posets $R$, so the sum
of their squares is at least $P(n-1)^2/P(n-2)$. For the upper bound, a
poset on $n$ points is determined by the $n$ posets obtained by deleting one
point, and each pair of points survives in $n-2$ of them. Shearer's
inequality~\cite{Shearer} then gives $P(n)^{n-2}\le P(n-1)^n$. For $n=22$,
\[
 5.3\times10^{49}<\frac{P(21)^2}{P(20)}\le P(22)\le P(21)^{11/10}
   <4.5\times10^{50}.
\]
The value found is $7.2\times10^{49}$. Both inequalities hold for every
earlier term as well.

\paragraph{Final arithmetic.}
The assembly of the layers from the table uses exact integer and rational
arithmetic. Every division in~\eqref{eq:four} and~\eqref{eq:peel} is exact,
and~\eqref{eq:a5} returns an integer. The weights~\eqref{eq:mult} of all
rows add up to $21\cdot20\cdot7^{19}$, the number of ways to choose the
ordered pair and a class for each of the other points, which confirms
that every assignment is covered once. We assembled $P(22)$ in several ways. During the run the result was formed
from the $4{,}362$ new values with coefficients prepared in advance. Afterwards
it was formed from the complete table, once with the program that also
rebuilds $P(6),\ldots,P(21)$ from the smaller tables, and once with the
separately written verifier that accompanies this paper, which sums the
explicit layers. The results coincide. The arithmetic of the first assembly
was also replayed in the proof assistant Lean~4.

\section{Results}\label{sec:results}

Table~\ref{tab:totals} gives the four totals over the posets on twenty-one
points. Equations~\eqref{eq:one}, \eqref{eq:two}, \eqref{eq:four}
and~\eqref{eq:peel} turn them into the twenty-two layers of
Table~\ref{tab:layers}.

\begin{table}[!htbp]
\centering
\small
\begin{tabular}{@{}ll@{}}
\toprule
Quantity & Value\\
\midrule
$A_2(21)$ & $1340481114650632411351880473765942367576781991230$\\
$A_3(21)$ & $3394484073670289223752561699961746335372051582150$\\
$A_4(21)$ & $4564598403359978909204749261424116714764352441035$\\
$A_5(21)$ & $3573194393750593759594809563380753360982113582419$\\
\midrule
$P(22)$ & $71555924581522336649448907874459537213444374743303$\\
$T(22)$ & $74185407413107857526886872764874547923913665447071$\\
\bottomrule
\end{tabular}
\caption{The numbers of ways to choose a poset on twenty-one labeled points
together with two, three, four or five pairwise incomparable points, the
number of labeled posets on twenty-two points (\texttt{A001035}), and the
number of labeled topologies on twenty-two points (\texttt{A000798}). Both
twenty-two-point counts have $50$ decimal digits.}
\label{tab:totals}
\end{table}

\begin{table}[!htbp]
\centering
\small
\begin{tabular}{@{}rr@{}}
\toprule
Minimal points $k$ & $L(22,k)$\\
\midrule
$1$ & $245154791976673637725789471723362051660870343642$\\
$2$ & $2574125315755073196120789453095301542439138608241$\\
$3$ & $9830194840771304349913790140950244028896401269020$\\
$4$ & $18669662405186590730639089349789604844546283701825$\\
$5$ & $20084232974783907200500896750266113544963150740554$\\
$6$ & $13101712777085510451847635065729428990267749802203$\\
$7$ & $5377324611065398663818802205153665171159624538832$\\
$8$ & $1410954025809150258372116861956340973862906695150$\\
$9$ & $236243137341034228315635995365421817524632726820$\\
$10$ & $24719795458936661120517709916985361932711828986$\\
$11$ & $1545612772953497093069008559386850367501741096$\\
$12$ & $53389371021308414934134012006175790153542290$\\
$13$ & $898001446862492455323136048855950214186820$\\
$14$ & $6129601578077475340405941281965501796070$\\
$15$ & $13725679584609448401418352272243461072$\\
$16$ & $8344211224800316010961656460299295$\\
$17$ & $1200039734159919947617169184954$\\
$18$ & $37081294594664406374899765$\\
$19$ & $227741540568127713820$\\
$20$ & $255597111525525$\\
$21$ & $46137322$\\
$22$ & $1$\\
\bottomrule
\end{tabular}
\caption{The number of labeled posets on twenty-two points with exactly $k$
minimal points. Rows $1$ and $2$ are multiples of $P(21)$. Rows $3$ to $6$
come from the table of classes, and rows $7$ to $22$ from the posets on at
most fifteen points. The column adds up to $P(22)$.}
\label{tab:layers}
\end{table}

The most common number of minimal points is five. The layers with three
to six minimal points, which are the ones computed here, contain
$86$ percent of all posets on twenty-two points. The two layers that
depend only on $P(21)$ contain $3.9$ percent.

For example, the row $k=6$ of Table~\ref{tab:layers} is
$\tfrac{22}{6}A_5(21)$. The alternative through~\eqref{eq:peel} would give
the same number as
$\binom{22}{6}G(16,6)-\sum_{j\ge7}\binom j6L(22,j)$. Solving for the unknown
sum, the tables imply
\[
 G(16,6)=1555362238304203069167143692475970279252567058 .
\]
A direct evaluation of this sum, as in Section~\ref{sec:moments}, would
check the new expansion~\eqref{eq:a5} at full size.

In the Stirling transform~\eqref{eq:stirling} for $T(22)$, the term with
twenty-two blocks is $P(22)$. The partitions into at most twenty-one blocks
add
\[
 \sum_{k=0}^{21}S(22,k)P(k)=\topoffset .
\]
These are the topologies in which at least two of the twenty-two points
belong to exactly the same open sets.

\section{Concluding remarks}

Counting by minimal points divides the posets on $n$ points into layers of
very different kinds. The thin layers with many minimal points come from
small posets and their ideals. The thick layers in the middle come from
antichains in posets on $n-1$ points. At twenty-two points the boundary
between the two kinds lies between six and seven minimal points, because
the ideal counts are known through fifteen points. The expansion of
Section~\ref{sec:five} moved the antichain side up by one layer without a
new table.

For twenty-three points the same division leaves the layers with three to
seven minimal points, that is, antichains of two to six points in posets on
twenty-two points. The table would have twenty free points. For six points
the two-level patterns can have three points on their smaller side, so
terms attached to triples of pairwise incomparable points appear, and a
table indexed by pairs no longer suffices. The alternative is the sum
$G(16,7)$ over the posets on sixteen points.

\section*{Data availability}
The repository at \url{https://github.com/Rafael-Ayala/posets-and-topologies-22}
contains the complete table \path{data/W22.tsv} with the origin of every
value, and the Python verifier \path{scripts/verify_table.py}, which
rebuilds Tables~\ref{tab:totals} and~\ref{tab:layers} from the table. The
script \path{scripts/erne_stege.py} rebuilds $P(4),\ldots,P(21)$ from the
sums~\eqref{eq:moment}, and \path{scripts/verify_congruences.py} derives
Table~\ref{tab:congruences}. The programs \path{src/reference_small.py} and
\path{src/worked_examples.py} repeat the small cases and the examples of
this paper from lists of posets. The changes to the row program
of~\cite{Li21} are given as a script that is applied to its published
source. The histograms and the earlier sums come from the repository for our
nineteen-point computation~\cite{data19}.

\end{document}

%% file: figures/layers.tex
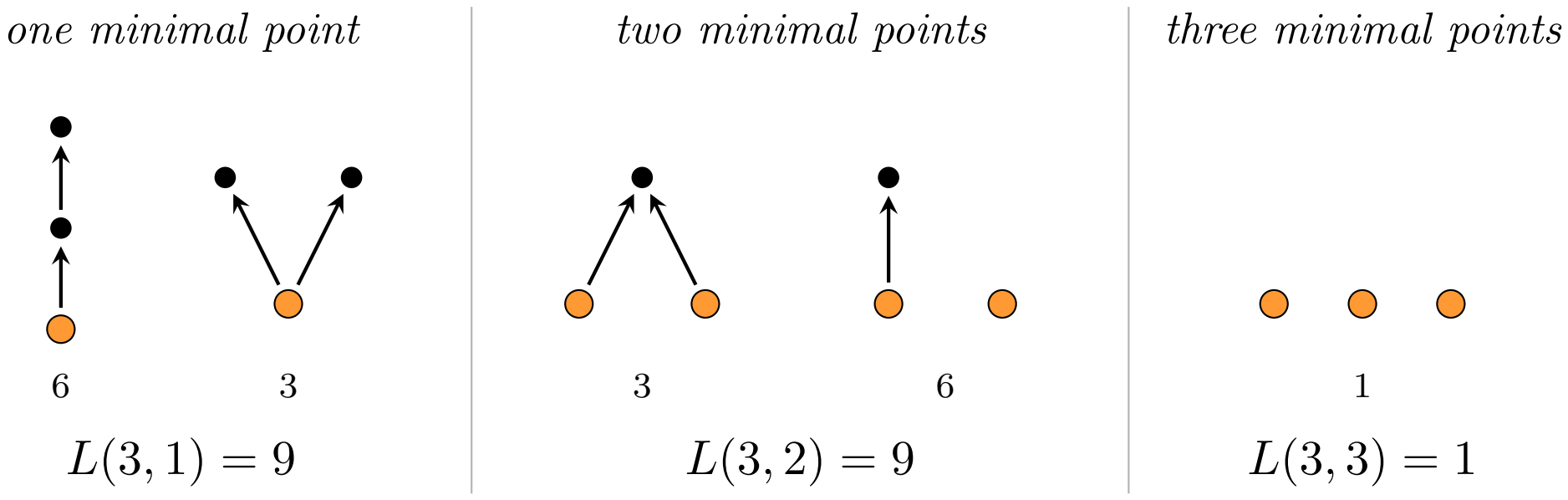
\begin{figure}[H]
\centering
\begin{tikzpicture}[x=1cm,y=1cm,>=stealth,
  pt/.style={circle,fill=black,inner sep=1.7pt},
  mn/.style={circle,draw=black,fill=orange!80,inner sep=2.2pt},
  rel/.style={->,thick,shorten >=1.5pt,shorten <=1.5pt},
  title/.style={font=\small\itshape}, lab/.style={font=\scriptsize}]
  \node[title] at (1.25,2.35) {one minimal point};
  \begin{scope}[shift={(0.3,0)}]
    \node[mn] (a) at (0,0) {}; \node[pt] (b) at (0,0.8) {}; \node[pt] (c) at (0,1.6) {};
    \draw[rel] (a)--(b); \draw[rel] (b)--(c);
    \node[lab] at (0,-0.45) {$6$};
  \end{scope}
  \begin{scope}[shift={(2.1,0)}]
    \node[mn] (a) at (0,0.2) {}; \node[pt] (b) at (-0.5,1.2) {}; \node[pt] (c) at (0.5,1.2) {};
    \draw[rel] (a)--(b); \draw[rel] (a)--(c);
    \node[lab] at (0,-0.45) {$3$};
  \end{scope}
  \node at (1.25,-1.05) {$L(3,1)=9$};
  \draw[gray!60] (3.55,-1.3)--(3.55,2.55);
  \node[title] at (6.15,2.35) {two minimal points};
  \begin{scope}[shift={(4.9,0)}]
    \node[mn] (a) at (-0.5,0.2) {}; \node[mn] (b) at (0.5,0.2) {}; \node[pt] (c) at (0,1.2) {};
    \draw[rel] (a)--(c); \draw[rel] (b)--(c);
    \node[lab] at (0,-0.45) {$3$};
  \end{scope}
  \begin{scope}[shift={(7.2,0)}]
    \node[mn] (a) at (-0.35,0.2) {}; \node[pt] (b) at (-0.35,1.2) {}; \node[mn] (c) at (0.55,0.2) {};
    \draw[rel] (a)--(b);
    \node[lab] at (0.1,-0.45) {$6$};
  \end{scope}
  \node at (6.15,-1.05) {$L(3,2)=9$};
  \draw[gray!60] (8.75,-1.3)--(8.75,2.55);
  \node[title] at (10.6,2.35) {three minimal points};
  \begin{scope}[shift={(10.6,0)}]
    \foreach \x in {-0.7,0,0.7} \node[mn] at (\x,0.2) {};
    \node[lab] at (0,-0.45) {$1$};
  \end{scope}
  \node at (10.6,-1.05) {$L(3,3)=1$};
\end{tikzpicture}
\caption{The five shapes of posets on three points. Arrows point upwards
in the order, and orange dots are the minimal points. The number under each
shape counts the ways to put the labels $1,2,3$ on it. For example, the
chain can be labeled in six ways, and the shape with one point below two
others in three ways, one for each choice of the lowest point. The $19$
labeled posets split into layers of $9$, $9$ and $1$.}
\label{fig:layers}
\end{figure}

%% file: figures/sources.tex
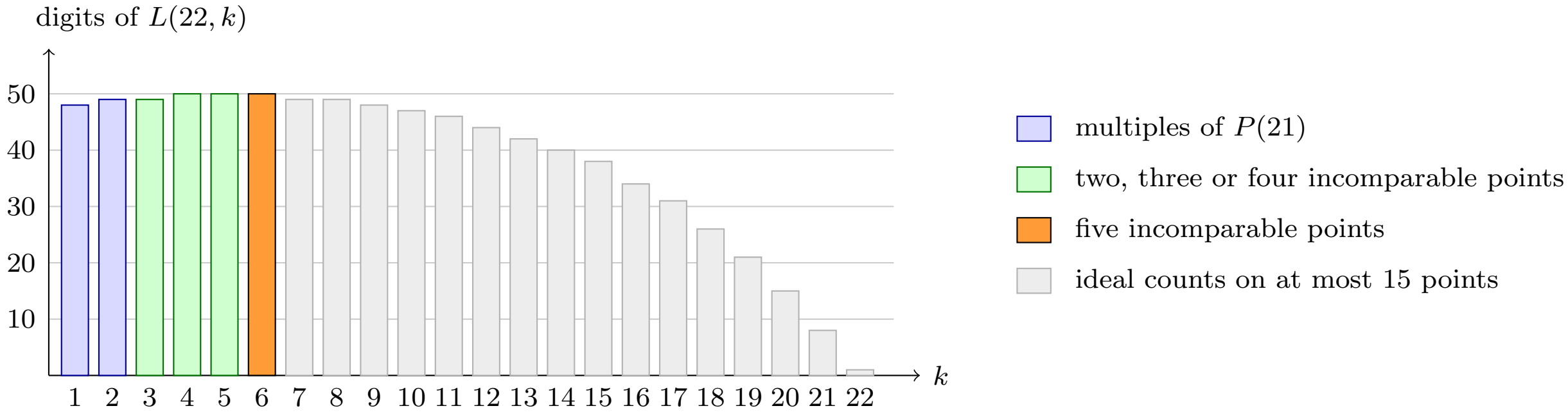
\begin{figure}[H]
\centering
\begin{tikzpicture}[x=0.385cm,y=0.058cm,font=\scriptsize,
  prev/.style={draw=blue!60!black,fill=blue!15},
  wheel/.style={draw=green!45!black,fill=green!19},
  new/.style={draw=black,fill=orange!78},
  hist/.style={draw=gray!60,fill=gray!14}]
  \foreach \y in {10,20,30,40,50} {
    \draw[gray!40] (0.3,\y)--(22.9,\y);
    \node[left] at (0.3,\y) {$\y$};}
  \draw[->] (0.3,0)--(23.6,0) node[right] {$k$};
  \draw[->] (0.3,0)--(0.3,58);
  \node[anchor=south west] at (-0.4,58.5) {digits of $L(22,k)$};
  \foreach \k/\d/\s in {1/48/prev,2/49/prev,3/49/wheel,4/50/wheel,5/50/wheel,6/50/new,7/49/hist,8/49/hist,9/48/hist,10/47/hist,11/46/hist,12/44/hist,13/42/hist,14/40/hist,15/38/hist,16/34/hist,17/31/hist,18/26/hist,19/21/hist,20/15/hist,21/8/hist,22/1/hist} {
    \filldraw[\s] (\k-0.36,0) rectangle (\k+0.36,\d);
    \node[below] at (\k,0) {$\k$};}
  \begin{scope}[shift={(26.2,46)}]
    \filldraw[prev] (0,0) rectangle (0.9,-4.4);
    \node[anchor=west] at (1.2,-2.2) {multiples of $P(21)$};
    \filldraw[wheel] (0,-9) rectangle (0.9,-13.4);
    \node[anchor=west] at (1.2,-11.2) {two, three or four incomparable points};
    \filldraw[new] (0,-18) rectangle (0.9,-22.4);
    \node[anchor=west] at (1.2,-20.2) {five incomparable points};
    \filldraw[hist] (0,-27) rectangle (0.9,-31.4);
    \node[anchor=west] at (1.2,-29.2) {ideal counts on at most $15$ points};
  \end{scope}
\end{tikzpicture}
\caption{The posets on twenty-two points by their number $k$ of minimal
points. The height of a bar is the number of decimal digits of $L(22,k)$.
The two blue layers follow from $P(21)$ by~\eqref{eq:one}
and~\eqref{eq:two}. The gray layers follow from the posets on at most
fifteen points by~\eqref{eq:peel}. The green and orange layers need the
totals $A_2(21),\ldots,A_5(21)$ of incomparable points on twenty-one points.
They contain most of the posets.}
\label{fig:sources}
\end{figure}

%% file: figures/bijection.tex
\begin{figure}[H]
\centering
\begin{tikzpicture}[x=1cm,y=1cm,>=stealth,
  pt/.style={circle,fill=black,inner sep=1.7pt},
  mn/.style={circle,draw=black,fill=orange!80,inner sep=2.2pt},
  gone/.style={circle,draw=black,fill=white,inner sep=2.2pt},
  rel/.style={->,thick,shorten >=1.5pt,shorten <=1.5pt},
  cross/.style={->,thick,blue!70!black,shorten >=1.5pt,shorten <=1.5pt},
  title/.style={font=\small\itshape}, lab/.style={font=\scriptsize},
  every label/.style={font=\scriptsize,label distance=0pt}]
  \begin{scope}
    \node[title] at (1.0,2.75) {$R$};
    \node[mn,label=below:$x$] (x) at (0,0) {};
    \node[mn,label=below:$a$] (a) at (1,0) {};
    \node[mn,label=below:$b$] (b) at (2,0) {};
    \node[pt,label=above:$c$] (c) at (0.5,1.3) {};
    \node[pt,label=above:$d$] (d) at (2,1.3) {};
    \draw[rel] (x)--(c); \draw[rel] (a)--(c); \draw[rel] (b)--(d);
    \node[lab,align=center] at (1.0,-1.0) {minimal points $x,a,b$};
  \end{scope}
  \draw[->,thick] (2.9,0.8)--(4.0,0.8) node[midway,above,font=\scriptsize] {delete $x$};
  \begin{scope}[shift={(5.0,0)}]
    \node[title] at (1.0,2.75) {$Q$};
    \node[mn,label=below:$a$] (a) at (0.4,0) {};
    \node[mn,label=below:$b$] (b) at (1.4,0) {};
    \node[pt,label=right:$d$] (d) at (1.4,0.9) {};
    \node[pt,label=above:$c$] (c) at (0.4,2.0) {};
    \draw[rel] (b)--(d);
    \draw[cross] (a)--(c);
    \draw[dashed,gray] (-0.35,1.45)--(2.25,1.45);
    \node[lab,anchor=west] at (2.3,0.45) {$I$};
    \node[lab,anchor=west] at (2.3,2.0) {$U$};
    \node[lab,align=center] at (1.0,-1.0) {$U=\{c\}$ was above $x$};
  \end{scope}
  \draw[->,thick] (8.3,0.8)--(9.7,0.8) node[midway,above,font=\scriptsize,align=center] {reverse the cut};
  \begin{scope}[shift={(10.7,0)}]
    \node[title] at (1.0,2.75) {$Q^*$};
    \node[pt,label=below:$c$] (c) at (1.4,-0.1) {};
    \node[mn,label=right:$b$] (b) at (1.4,1.0) {};
    \node[pt,label=right:$d$] (d) at (1.4,2.0) {};
    \node[mn,label=below:$a$] (a) at (0.2,1.0) {};
    \draw[cross] (c)--(b);
    \draw[rel] (b)--(d);
    \node[lab,align=center] at (1.0,-1.0) {$a$ and $b$ incomparable};
  \end{scope}
\end{tikzpicture}
\caption{The construction in the proof of Proposition~\ref{prop:bijection}
with $S=\{a,b\}$. In $R$ the minimal points are $x$, $a$ and $b$. Deleting
$x$ leaves $Q$, in which the points not above $x$ form the ideal
$I=\{a,b,d\}$ with minimal points $a,b$. Across the cut the only comparison
of $Q$ is $a<c$, drawn in blue. Reversing the cut makes $c$ lie below the
points of $I$ that were not below it, namely $b$ and $d$, and removes the
comparison with $a$. In $Q^*$ the points $a$ and $b$ are no longer minimal,
but they are still incomparable, and the points above or equal to one of
them are again $a,b,d$.}
\label{fig:bijection}
\end{figure}
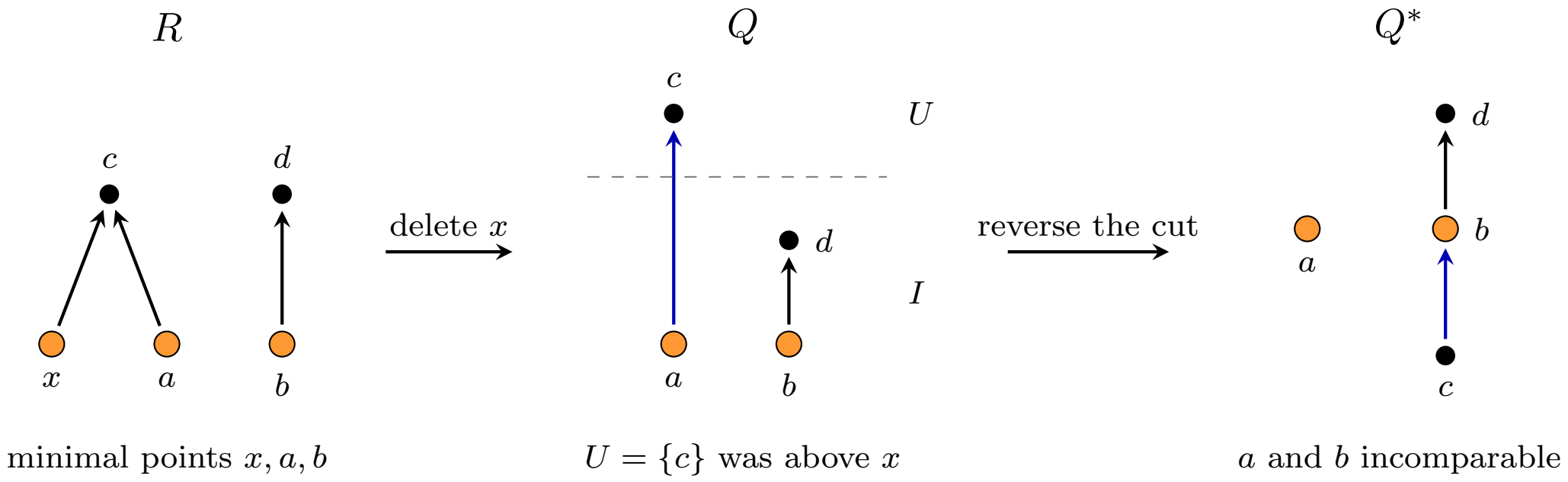

%% file: figures/wheel.tex
\begin{figure}[H]
\centering
\begin{tikzpicture}[x=1cm,y=1cm,>=stealth,
  cls/.style={circle,draw=black,fill=blue!12,minimum size=1.02cm,inner sep=0pt,font=\small},
  ctr/.style={circle,draw=black,fill=orange!55,minimum size=1.02cm,inner sep=0pt,font=\small},
  opt/.style={->,thick,shorten >=2pt,shorten <=2pt},
  lab/.style={font=\scriptsize,align=center}]
  \node[ctr] (c) at (0,0) {$c$};
  \node[cls] (z0) at (270:2.6) {$z_0$};
  \node[cls] (z1) at (210:2.6) {$z_1$};
  \node[cls] (z2) at (150:2.6) {$z_2$};
  \node[cls] (z3) at (90:2.6) {$z_3$};
  \node[cls] (z4) at (30:2.6) {$z_4$};
  \node[cls] (z5) at (330:2.6) {$z_5$};
  \draw[opt] (z0)--(z1); \draw[opt] (z1)--(z2); \draw[opt] (z2)--(z3);
  \draw[opt] (z0)--(z5); \draw[opt] (z5)--(z4); \draw[opt] (z4)--(z3);
  \draw[opt] (z0)--(c); \draw[opt] (z1)--(c); \draw[opt] (z5)--(c);
  \draw[opt] (c)--(z2); \draw[opt] (c)--(z3); \draw[opt] (c)--(z4);
  \node[lab] at (270:3.55) {below both};
  \node[lab,anchor=east] at (-3.0,-1.3) {below $x$ only};
  \node[lab,anchor=east] at (-3.0,1.3) {above $y$ only};
  \node[lab] at (90:3.55) {above both};
  \node[lab,anchor=west] at (3.0,1.3) {above $x$ only};
  \node[lab,anchor=west] at (3.0,-1.3) {below $y$ only};
  \begin{scope}[shift={(5.9,0.6)}]
    \node[font=\small\itshape,anchor=west] at (-0.2,1.9) {points in two different classes};
    \draw[opt] (0,1.2)--(0.8,1.2);
    \node[lab,anchor=west] at (0.9,1.2) {optional, pointing upwards};
    \node[lab,anchor=west] at (-0.2,0.5) {forced: $z_0$--$z_2$, $z_0$--$z_3$, $z_0$--$z_4$,};
    \node[lab,anchor=west] at (-0.2,0.1) {$z_1$--$z_3$, $z_1$--$z_4$, $z_5$--$z_2$, $z_5$--$z_3$};
    \node[lab,anchor=west] at (-0.2,-0.6) {impossible: $z_1$--$z_5$, $z_2$--$z_4$};
  \end{scope}
\end{tikzpicture}
\caption{The seven classes of a point with respect to an ordered pair
$(x,y)$ of incomparable points. The center $c$ holds the points
incomparable with both. An arrow from one class to another means that a
point of the first may lie below a point of the second, but need not.
Each rim class is joined in this way to its two neighbors and to the
center. The three classes at the bottom contain the points below $x$ or
$y$, the three at the top the points above $x$ or $y$. A point below $x$ only and a
point below $y$ only can never be compared, and the same holds above.
All other pairs of rim classes are forced to be comparable through $x$ or
$y$.}
\label{fig:wheel}
\end{figure}
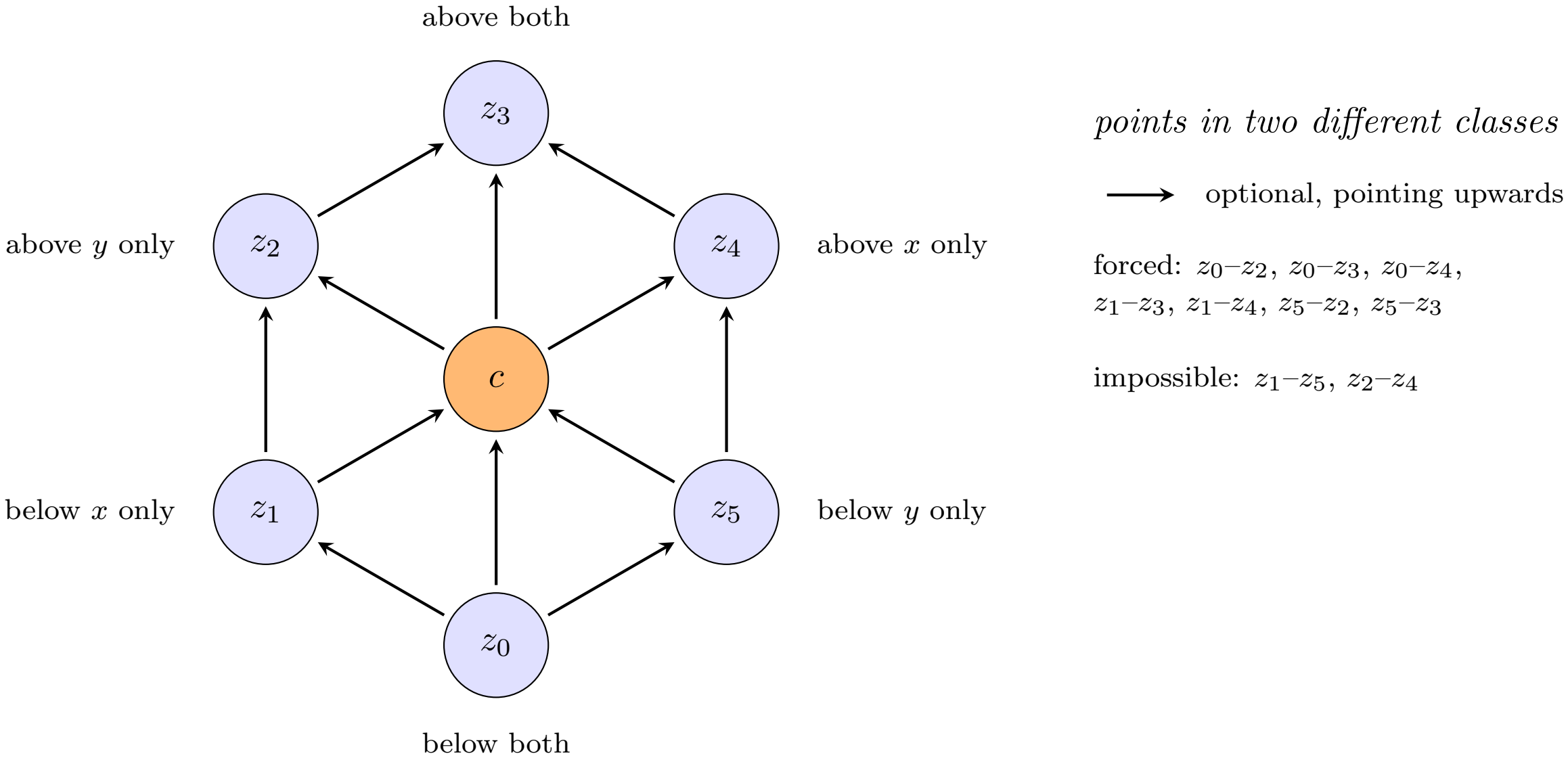

%% file: figures/table4.tex
\begin{figure}[H]
\centering
\small
\begin{tabular}{@{}llrrrrr@{}}
\toprule
Classes of the two free points & $(c;z_0,\ldots,z_5)$ & $W$ & Images & $\mu$ &
 To $2A_2$ & To $6A_3$\\
\midrule
same rim class & $(0;0,0,0,0,0,2)$ & $3$ & $6$ & $12$ & $216$ & $0$\\
neighboring rim classes & $(0;0,0,0,0,1,1)$ & $2$ & $6$ & $24$ & $288$ & $0$\\
rim classes two steps apart & $(0;0,0,0,1,0,1)$ & $1$ & $6$ & $24$ & $144$ & $0$\\
opposite rim classes & $(0;0,0,1,0,0,1)$ & $1$ & $3$ & $24$ & $72$ & $0$\\
center and a rim class & $(1;0,0,0,0,0,1)$ & $2$ & $6$ & $24$ & $288$ & $288$\\
both in the center & $(2;0,0,0,0,0,0)$ & $3$ & $1$ & $12$ & $36$ & $72$\\
\midrule
 & & & & & $1044$ & $360$\\
\bottomrule
\end{tabular}
\caption{The table for two free points and the sums~\eqref{eq:a2}
and~\eqref{eq:a3} on four points. Each line stands for all rotations and
reflections of its rim sizes, whose number is given under ``Images''. The
last two columns are $\mu\cdot W$ times the number of images, and the same
times $c$. Dividing the totals by $2$ and by $6$ gives $A_2(4)=522$ and
$A_3(4)=60$. Both agree with a direct count over the $219$ posets on four
points. The numbers $\mu$ times the images add up to $4\cdot3\cdot7^2=588$.}
\label{fig:table4}
\end{figure}

%% file: figures/patterns.tex
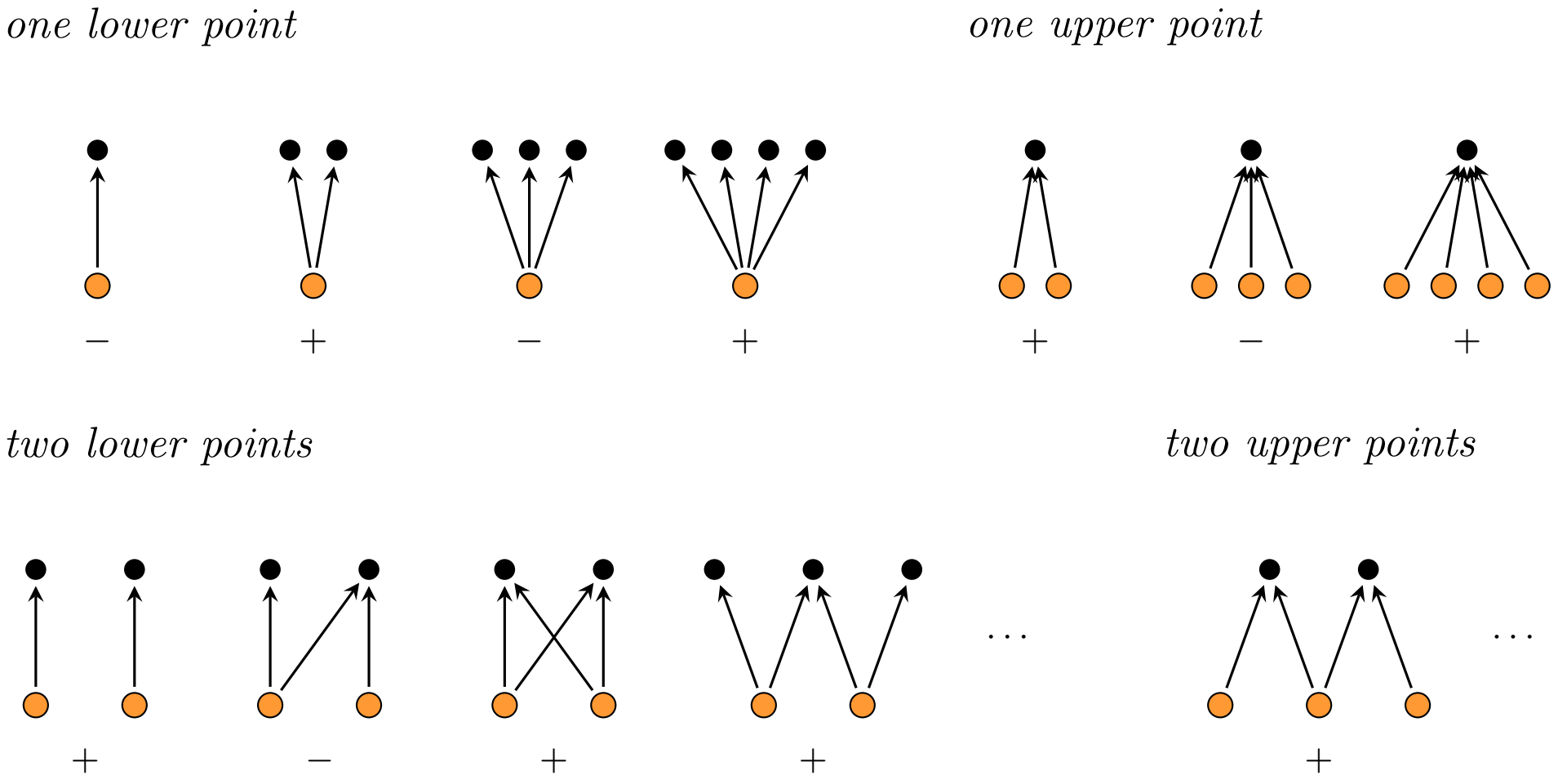
\begin{figure}[H]
\centering
\begin{tikzpicture}[x=1cm,y=1cm,>=stealth,
  lo/.style={circle,draw=black,fill=orange!80,inner sep=2.0pt},
  up/.style={circle,fill=black,inner sep=1.7pt},
  rel/.style={->,semithick,shorten >=1.2pt,shorten <=1.2pt},
  title/.style={font=\small\itshape}, lab/.style={font=\scriptsize}]
  \node[title,anchor=west] at (-0.4,2.1) {one lower point};
  \foreach \i/\n/\sg in {0/1/-,1/2/+,2/3/-,3/4/+} {
    \begin{scope}[shift={(\i*1.75,0)}]
      \node[lo] (a) at (0.5,0) {};
      \foreach \j in {1,...,\n} {
        \node[up] (u\j) at ({0.5+0.38*(\j-(\n+1)/2)},1.1) {};
        \draw[rel] (a)--(u\j);}
      \node[lab] at (0.5,-0.45) {$\sg$};
    \end{scope}}
  \node[title,anchor=west] at (7.4,2.1) {one upper point};
  \foreach \i/\n/\sg in {0/2/+,1/3/-,2/4/+} {
    \begin{scope}[shift={(7.6+\i*1.75,0)}]
      \node[up] (a) at (0.5,1.1) {};
      \foreach \j in {1,...,\n} {
        \node[lo] (l\j) at ({0.5+0.38*(\j-(\n+1)/2)},0) {};
        \draw[rel] (l\j)--(a);}
      \node[lab] at (0.5,-0.45) {$\sg$};
    \end{scope}}
  \begin{scope}[shift={(0,-3.4)}]
    \node[title,anchor=west] at (-0.4,2.1) {two lower points};
    \begin{scope}[shift={(0,0)}]
      \node[lo] (a) at (0,0) {}; \node[lo] (b) at (0.8,0) {};
      \node[up] (c) at (0,1.1) {}; \node[up] (d) at (0.8,1.1) {};
      \draw[rel] (a)--(c); \draw[rel] (b)--(d);
      \node[lab] at (0.4,-0.45) {$+$};
    \end{scope}
    \begin{scope}[shift={(1.9,0)}]
      \node[lo] (a) at (0,0) {}; \node[lo] (b) at (0.8,0) {};
      \node[up] (c) at (0,1.1) {}; \node[up] (d) at (0.8,1.1) {};
      \draw[rel] (a)--(c); \draw[rel] (b)--(d); \draw[rel] (a)--(d);
      \node[lab] at (0.4,-0.45) {$-$};
    \end{scope}
    \begin{scope}[shift={(3.8,0)}]
      \node[lo] (a) at (0,0) {}; \node[lo] (b) at (0.8,0) {};
      \node[up] (c) at (0,1.1) {}; \node[up] (d) at (0.8,1.1) {};
      \draw[rel] (a)--(c); \draw[rel] (b)--(d); \draw[rel] (a)--(d); \draw[rel] (b)--(c);
      \node[lab] at (0.4,-0.45) {$+$};
    \end{scope}
    \begin{scope}[shift={(5.7,0)}]
      \node[lo] (a) at (0.2,0) {}; \node[lo] (b) at (1.0,0) {};
      \node[up] (c) at (-0.2,1.1) {}; \node[up] (d) at (0.6,1.1) {}; \node[up] (e) at (1.4,1.1) {};
      \draw[rel] (a)--(c); \draw[rel] (a)--(d); \draw[rel] (b)--(d); \draw[rel] (b)--(e);
      \node[lab] at (0.6,-0.45) {$+$};
    \end{scope}
    \node[lab] at (7.9,0.55) {$\cdots$};
    \node[title,anchor=west] at (9.0,2.1) {two upper points};
    \begin{scope}[shift={(9.8,0)}]
      \node[up] (a) at (0.2,1.1) {}; \node[up] (b) at (1.0,1.1) {};
      \node[lo] (c) at (-0.2,0) {}; \node[lo] (d) at (0.6,0) {}; \node[lo] (e) at (1.4,0) {};
      \draw[rel] (c)--(a); \draw[rel] (d)--(a); \draw[rel] (d)--(b); \draw[rel] (e)--(b);
      \node[lab] at (0.6,-0.45) {$+$};
    \end{scope}
    \node[lab] at (12.0,0.55) {$\cdots$};
  \end{scope}
\end{tikzpicture}
\caption{Two-level patterns. Each arrow is a comparison of the poset,
pointing upwards. Orange points are lower points and black points are upper
points, and no point is both. The sign under a pattern is $+$ for an even
number of arrows and $-$ for an odd number. A pattern inside a set of five points has at most
five points, so one of its two sides has at most two. In the first row
this side is a single point. In the second row it is a pair, joined to two
or three points on the other side in every way that uses all the points.}
\label{fig:patterns}
\end{figure}